\documentclass[12pt]{article} 
\usepackage{amssymb}
\usepackage{graphicx}
\usepackage{amsmath}
\usepackage{amsfonts}
\usepackage{hyperref}
\usepackage[driver=pdftex]{geometry}

\usepackage[utf8]{inputenc}
\DeclareUnicodeCharacter{03C3}{}
\newcommand{\singlespacing}{\let\CS=\@currsize\renewcommand{\baselinestreatch}{1.0}\tiny\CS}
\newcommand{\doublespacing}{\let\CS=\@currsize\renewcommand{\baselinestreatch}{1.5}\tiny\CS}

 \newtheorem{thm}{Theorem}[section]
 
 \newtheorem{lem}{Lemma}[section]
 \newtheorem{cor}{Corollary}[section]

 \numberwithin{equation}{section}
\begin{document}
\begin{center}
\textbf{On The Rigidity Of Non-Compact Yamabe Solitons}

\vskip.1in
Rahul Poddar$^1$, Ramesh Sharma$^2$\\
\vskip.1in
$^1$Harish-Chandra Research Institute, Prayagraj, 211019, UP, INDIA. \\E-mail:  rahul27poddar@gmail.com\\
$^1$N$\bar{a}$land$\bar{a}$ University, Rajgir, 803116, Bihar, INDIA. E-mail: r.poddar@nalandauniv.edu.in  \footnote{Current Affiliation} \\
$^2$University of New Haven, West Haven, CT 06516, USA. E-mail: rsharma@newhaven.edu\\
$^2$Sri Sathya Sai Institute of Higher Learning, Prasanthi Nilayam, 515134, AP, INDIA. E-mail: rsharma@newhaven.edu
\end{center}

\begin{abstract} 
\noindent
In this article, we investigate complete non-compact Yamabe solitons. First, we characterize Yamabe solitons with harmonic Weyl tensor. Then, we establish some rigidity results for Yamabe solitons whose scalar curvature is invariant under the potential vector field and satisfies appropriate conditions on the Ricci curvature. Our analysis in this setting relies on maximum principle techniques, regularity assumptions, and decay of the scalar curvature at infinity. Finally, providing an alternative proof of the homotheticity of a real holomorphic conformal vector field on a K\"ahler manifold of dimension $> 2$, and applying it to an associated Yamabe soliton, we show that the underlying manifold is isometric to the complex Euclidean space.
\end{abstract}
 


\section{Introduction} 
In order to solve the Yamabe problem, Hamilton \cite{hamilton1988ricci}  introduced the Yamabe flow as the evolution equation
\begin{equation}\label{1.1}
\frac{\partial g(t)}{\partial t}=-R(t) g(t)
\end{equation}
from the initial metric $g_0$ to a metric $g(t)$ over time $t$, where $R(t)$ denotes the scalar curvature of $g(t)$. We may note that the Yamabe flow corresponds to the fast diffusion case of the porous medium equation (the plasma equation) in mathematical physics (Burchard, McCann and Smith \cite{burchard2008explicit}).\\

\noindent
Just as a Ricci soliton is a special solution of the Ricci flow, a Yamabe soliton is a special solution of the Yamabe flow that moves by one parameter family of diffeomorphisms $\phi_t$ generated by a time-dependent vector field $W_t$ on $M$, and homotheties, i.e., $g(t)=\sigma(t)\phi_t ^{*}g$ where $\sigma$ is a positive real valued function of the parameter $t$. Substituting the foregoing equation in the Yamabe flow equation (\ref{1.1}) and setting $-\dot \sigma (0)=\rho$ gives the equation
\begin{equation}\label{1.2}
\pounds_V g=2(R-\rho)g,
\end{equation}
where $g$ is the initial metric $g(0)$ of the Yamabe flow, $V$ is a time-independent vector field such that $W_t = -\frac{1}{2\sigma(t)}V$, $R$ the scalar curvature of $g$, and $\rho$ is a real constant defined earlier.  The Riemannian manifold $(M,g)$ with a vector field $V$  and a constant $\rho$, satisfying the equation (\ref{1.2}) is called a Yamabe soliton. The Yamabe soliton is said to be shrinking, steady, or expanding when $\rho > 0, = 0, < 0$ respectively. In particular,  if $V = \nabla f$ (up to the addition of a Killing vector field) for a smooth function $f$, where $\nabla$ denotes the gradient operator of $g$, then a Yamabe soliton is called a gradient Yamabe soliton in which case equation (\ref{1.2}) assumes the form
\begin{equation}\label{1.3}
\nabla \nabla f = (R-\rho)g.
\end{equation} 
 The gradient Yamabe soliton is trivial when $f$ is constant. For more details on Yamabe solitons, we refer the reader to \cite{brendle2007convergence, C-D, chow1992yamabe, daskalopoulos2013classification, deshmukh2018note, fujii2021classification, hsu2012note, ma2012remarks, ma, maeta}.\\
 
 \noindent
 It is evident from equation (\ref{1.2}) that the vector field $V$ is conformal, given by
 \begin{equation}\label{1.4}
     \pounds_V g = 2\sigma g,
 \end{equation}
where $\sigma =R-\rho$ is the conformal scale factor. $V$ is said to be homothetic if $\sigma$ is constant, and Killing if $\sigma = 0$.\\

\noindent
The remainder of the paper is organized as follows. Section 2 deals with the characterization of Yamabe solitons with harmonic Weyl tensor. In Section 3, we investigate Yamabe solitons whose scalar curvature remains invariant under the potential vector field and various other conditions.  Finally, we provide an alternative proof for conformal vector fields that are also real holomorphic,  in K\"ahler geometry, apply the result to an associated Yamabe soliton in order to show that the underlying manifold is isometric to the complex Euclidean space. 

\section{Yamabe Solitons With Harmonic Weyl Tensor}
\noindent
It is now well known that a Yamabe soliton on a closed (i.e., compact without boundary) $n$-dimensional manifold with $n \ge 3$ has constant scalar curvature (Cerbo and Disconzi \cite{di2008yamabe}, Chow, Lu and Ni \cite{lu2006hamilton}, Poddar-Sharma-Balasubramanian  \cite{poddar2024remarks}). In the special case of a compact gradient Yamabe soliton, this result was proved by Daskalopoulos and Sesum \cite{daskalopoulos2013classification} and Hsu \cite{hsu2012note}.\\

\noindent
The classification of locally conformally flat (vanishing Weyl curvature) complete (not necessarily closed) gradient Yamabe soliton has also been studied well. Daskalopoulus and Sesum \cite{daskalopoulos2013classification} established the following result `` All locally conformally flat complete Yamabe gradient solitons with positive sectional curvature are rotationally symmetric." Subsequently, Cao, Sun and Zhang \cite{Cao-Sun-Zhang2011} noticed from the special nature of gradient Yamabe soliton that it admits a special global warped product  structure with a $1$-dimensional base and the warping function given by $|Df|$, and proved the following result `` Let ($M^n,g,f$) be a non-trivial complete gradient Yamabe soliton. Then either (i) $f$ has a unique critical point at some point $x_0 \in M^n$, and ($M^n,g,f$) is rotationally symmetric and is the warped product ($[0,\infty),dr^2)\times _{|Df|}(S^{n-1},g^{*}_{can}$), where $g^{*}_{can}$ is the round metric on $S^{n-1}$, or (ii) $f$ has no critical point and ($M^n,g,f$) is the warped product :($\mathbb{R},dr^2)\times _{|Df|}(N^{n-1},g^{*}$), where ($N,g^{*}$) is a Riemannian manifold of constant scalar curvature $R^{*}$. For locally conformally flat case, they proved `` Let ($M^n,g,f$) be a non-trivial complete gradient locally conformally flat Yamabe soliton such that $f$ has no critical point. Then ($M^n,g,f$) is the warped product ($R,dr^2)\times _{|Df|}(N^{n-1},g^{*})$ where ($N^{n-1},g^{*}$) is of constant sectional curvature".\\

\noindent
Taking into account the above mentioned results, and also the following result of Munteanu and Sesum \cite{Munteanu-Sesum} ``Any $n$-dimensional complete gradient shrinking Ricci soliton with harmonic Weyl tensor is a finite quotient of $\mathbb{R}^n$, $S^{n-1}\times \mathbb{R}$ or $S^n$", it would be interesting to study a Yamabe soliton with harmonic Weyl tensor, i.e., satisfying $div\ W=0$, where $W$ is the Weyl tensor. We notice that Einstein metrics (that  evidently has constant scalar curvature) and locally conformally flat metrics are special cases of Riemannian metrics satisfying  $div\ W=0$. Motivated by these facts, we establish the following result.

\begin{thm}
    Let  $(M,g,V)$ be an $n$-dimensional ($n\ge 4$) complete Yamabe soliton whose Weyl tensor $W$ is harmonic. Then $W$ annihilates the gradient of the scalar curvature $R$. If $M$ has dimension 4, then  either the scalar curvature is constant or $W$ vanishes on an open dense subset of $M$. For any $n\ge 4$,  if $V$ is gradient = $\nabla f$ such that $f$ has no critical point and $|\nabla f|$ is non-constant, then $M$ is the warped product ($\mathbb{R},dr^2)\times _{|Df|}(N^{n-1},g^{*}$) where ($N,g^{*}$) is Einstein, $W$ annihilates $\nabla f$ and vanishes in dimension 4. 
\end{thm}
\textbf{Remarks:} (i) In the gradient case of the above theorem, $f$ has either (i) a unique critical point, or (ii) no critical point. For (i), it was shown (mentioned earlier) in \cite{Cao-Sun-Zhang2011} without assuming $div\ W=0$, that ($M^n,g,f$) is rotationally symmetric and is the warped product ($[0,\infty),dr^2)\times _{|Df|}(S^{n-1},g^{*}_{can}$), where $g^{*}_{can}$ is the round metric on $S^{n-1}$.  (ii) The non-constancy of $|\nabla f |$ in the second part of the above theorem is required in view of the following example: Consider $M$ as the direct product: $ \mathbb{R}_{x_1} \times (\mathbb{R}_{x_2} \times S^2)$ and the function $f=f(x_1,x_2,\theta, \phi)=x_1$ ($\theta, \phi$ being the coordinates on $S^2$) and $\rho =2$. Then we have $R=2$ and 
\begin{equation*}
\nabla \nabla f=(R-\rho)g=0.
\end{equation*}
So, this is a complete gradient Yamabe soliton with $|\nabla f| =1$, and the product $M$ is obviously locally symmetric and hence $div\ W=0$. However, the fiber $\mathbb{R}_{x_2} \times S^2$ is not Einstein.\\

\noindent
\textbf{Proof of Theorem 2.1} The conformal vector field $V$ ($\pounds_V g=2\sigma g$) defining the Yamabe soliton (\ref{1.2}) with $\sigma =R-\rho$, satisfies the following integrability conditions (Yano \cite{yano1970integral}):

\begin{equation}\label{2.1}
    \pounds_V  \Gamma^{i}_{\ jk} =  \delta^{i}_{j}\sigma_k +  \delta^{i}_{k}\sigma_j -  g_{jk}\sigma^{i}. 
\end{equation}
\begin{equation}\label{2.2}
    \pounds_V W^{h}_{\ kij} = 0,
\end{equation}
where $\Gamma^{i}_{\ jk}$ and $W^{h}_{\ kij}$ are the components of the Levi-Civita connection and the Weyl tensor of $g_{ij}$, and $\sigma_i = \nabla_i \sigma$. Weyl tensor components $W^{h}_{\ kij}$ are given by
\begin{eqnarray*}
W^{h}_{\ kij}&=&R^{h}_{\ kij}+\frac{1}{n-2}(\delta ^{h}_{j}R_{ki}-\delta ^{h}_{i}R_{kj}+g_{ki}R^{h}_{j}-g_{kj}R^{h}_{i})\nonumber\\
&+&\frac{R}{(n-1)(n-2)}(\delta ^{h}_{i}g_{kj}-\delta ^{h}_{j}g_{ki}).
\end{eqnarray*}
At this point, we recall the following commutation formula between $\pounds_V$ and $\nabla_i$, acting on the Weyl tensor:
\begin{eqnarray}\label{2.3}
    \pounds_V \nabla_{i} W^{j}_{\ klm} - \nabla_i \pounds_V W^{j}_{\ klm} &=& (\pounds_V \Gamma^{j}_{\ ip})W^{p}_{\ klm} - (\pounds_V \Gamma^{p}_{\ ik})W^{j}_{\ plm} \nonumber\\ &-& (\pounds_V \Gamma^{p}_{\ il})W^{j}_{\ kpm} - (\pounds_V \Gamma^{p}_{\ im})W^{j}_{\ klp}.
\end{eqnarray}
Contracting this equation at $i$ and $j$, we get
\begin{eqnarray}\label{2.4}
    \pounds_V \nabla_{i} W^{i}_{\ klm} - \nabla_i \pounds_V W^{i}_{\ klm} &=& (\pounds_V \Gamma^{i}_{\ ip})W^{p}_{\ klm} - (\pounds_V \Gamma^{p}_{\ ik})W^{i}_{\ plm} \nonumber\\ &-& (\pounds_V \Gamma^{p}_{\ il})W^{i}_{\ kpm} - (\pounds_V \Gamma^{p}_{\ im})W^{i}_{\ klp}.
\end{eqnarray}
By our hypothesis, $\nabla_i W^{i}_{\ klm} = 0$. Hence the first term on the left-hand side of the equation (\ref{2.4}) vanishes, and the second term vanishes by equation (\ref{2.2}). The use of equation (\ref{2.1}) and the symmetries and tracelessness of $W$, in equation (\ref{2.4}) provides
\begin{equation}\label{2.5}
    (n-3)\sigma_i W^{i}_{\ jkl} = 0,
\end{equation}
where we also used the cyclic property of the Weyl tensor:
\begin{equation*}
    W^{p}_{\ klm}  +W^{p}_{\ lmk} +W^{p}_{\ mkl} = 0.
\end{equation*}
For $n>3$, equation (\ref{2.5}) yields
\begin{equation}\label{2.6}
    W^{i}_{\ jkl} \sigma_i = 0.
\end{equation}
As $\sigma = R - \rho$, the above equation assumes the form 
\begin{equation}\label{2.7}
   W^{i}_{\ jkl} \nabla_i R = 0.
\end{equation}
Thus, the Weyl tensor annihilates $\nabla R$. In dimension $4$, we recall the following result of Eardley, Isenberg, Marsden and Moncrief \cite{EIMM} ``Let ($M,g$) be a $4$-dimensional smooth manifold (Riemannian or semi-Riemannian) with a non-vanishing non-null vector field $V$ annihilated by the Weyl tensor of $g$. Then $M$ is locally conformally flat." Its proof dwells on a straightforward combinatorial computations using symmetries, tracelessness and cyclic property (like the Bianchi first identity of the Riemann curvature tensor) of the Weyl tensor. In view of this result, and equation (\ref{2.7}), it follows that either $R$ is constant or $W$ vanishes on an open dense subset of $M$. By the way, this also follows from the formula: $W_i ^{kpq}W_{jkpq}=|W|^2 g_{ij}$  (Derdzinski \cite{Derdzinski}) for a $4$-dimensional Riemannian manifold, by taking inner product with $\nabla^{i}R$ and using equation (\ref{2.7}).\\

\noindent
For the gradient case $V=\nabla f$ for a smooth function $f$ with no critical point, as noted earlier \cite{Cao-Sun-Zhang2011}, $M$ is the warped product ($\mathbb{R},dr^2)\times _{|Df|}(N^{n-1},g^{*}$), where ($N,g^{*}$) is a Riemannian manifold of constant scalar curvature. Using the condition $div\ W=0$ and the following result of Gebarowski  \cite{Gebarowski1994}: ``If the Weyl conformal tensor of the $n$-dimensional warped product manifold $M_1 \times_F M_2$ (where dim $M_1=1$ and $F$ is the non-constant warping function on $M_1$) is nearly conformally symmetric (also known as having harmonic Weyl tensor, then the fiber manifold $M_2$ is Einstein and has constant scalar curvature if $n=3$" and the warped product structure of the gradient Yamabe soliton: ($\mathbb{R},dr^2)\times _{|Df|}(N^{n-1},g^{*})$ along with the hypotheses that warping function $|\nabla f|$ is nowhere vanishing and non-constant, we conclude that ($N,g^{*}$) is Einstein. Noting the warping function $|\nabla f| =f^{\prime}(r)$ and taking local coordinates ($x^a$) (indices $a,b,c,d$ run over $2,3,...,n$) on the fiber $N$ ($r$ is already a coordinate on the base $\mathbb{R}$), so that $\partial_r, \partial_a$ (where $\partial_r =\frac{\partial}{\partial r}, \partial_a=\frac{\partial}{\partial x^a}$) are local coordinate vector fields on $M$, we now recall the following warped product formulas from O'Neill \cite{O'Neill}:
\begin{equation}\label{2.8}
    Rm(\partial_a, \partial_r)\partial_r = -\frac{f^{\prime \prime \prime}}{f^{\prime}}\partial_a,  Rm(\partial_a,\partial_b)\partial_r = 0, \hskip .1in  Rm(\partial_a,\partial_r)\partial_b = \frac{f^{\prime \prime \prime}}{f^{\prime}}g(\partial_a,\partial_b)\partial_r
\end{equation}

\begin{equation}\label{2.9}
g(Rm(\partial_a,\partial_b,\partial_c),\partial_d) = g(Rm^{*}(\partial_a,\partial_b,\partial_c),\partial_d) - \bigg(\frac{f^{\prime \prime}}{f^{\prime}}\bigg)^{2}[g_{bc}g_{ad} - g_{ac}g_{bd}]
\end{equation}

\begin{equation}\label{2.10}
    Ric(\partial_r,\partial_r) = -\frac{n-1}{f^{\prime}}f^{\prime \prime \prime}, \hskip .1in Ric(\partial_r,\partial_a) = 0
\end{equation}

\begin{equation}\label{2.11}
    Ric(\partial_a,\partial_b) =Ric^{*}(\partial_a,\partial_b) - \bigg[\frac{f^{\prime \prime \prime}}{f^{\prime}                                                                                                                                                                                                                                                                                                                                                                                       } + (n-2)\bigg(\frac{f^{\prime \prime}}{f^{\prime}}\bigg)^{2}\bigg]g_{ab}
\end{equation}

\begin{equation}\label{2.12}
    R =\frac{R^{*}}{(f^{\prime})^2} - 2(n-1)\frac{f^{\prime \prime \prime}}{f^{\prime}} - (n-1)(n-2)\bigg(\frac{f^{\prime \prime}}{f^{\prime}}\bigg)^{2}
\end{equation}
where a prime denotes derivative with respect to $r$, and $Rm$, $Ric$ and $R$ denote the curvature tensor, Ricci tensor and scalar curvature of $M$, while the symbols with a superscript $*$ denote the corresponding quantities of the fiber $N$. Using the formulas (\ref{2.8}),  through (\ref{2.12}) we compute
\begin{equation}\label{2.13}
    g(W(\partial_a,\partial_r,\partial_r),\partial_b) = -\frac{1}{n-2}Ric^{* 0}(\partial_a,\partial_b)
\end{equation}
\begin{equation}\label{2.14}
    g(W(\partial_a,\partial_b,\partial_c),\partial_r) = 0
\end{equation}
\begin{eqnarray}\label{2.15}
&&g(W(\partial_a,\partial_b,\partial_c),\partial_d)= g(W^{*}(\partial_a,\partial_b,\partial_c),\partial_d) - \frac{1}{(n-2)(n-3)}[g_{bd}Ric^{* 0}(\partial_a,\partial_c)\nonumber\\
&-& g_{ad}Ric^{* 0}(\partial_b,\partial_c) + g_{ac}Ric^{* 0}(\partial_b,\partial_d)- g_{bc}Ric^{* 0}(\partial_a,\partial_d)]
\end{eqnarray}
where $W^{*}$ and $Ric^{* 0}$ denote the Weyl tensor and trace-free Ricci tensor of $(N,g^{*})$ respectively. As found earlier, $g^{*}$ is Einstein and hence from equations (\ref{2.13}) and (\ref{2.14}) we now conclude that $W$ annihilates $\partial_r$ and as $\nabla f = f^{\prime}(r)\partial_r$, $W$ annihilates $\nabla f$ as well. In dimension $4$, as $N$ is $3$-dimensional and Einstein, and its Weyl tensor $W^{*}$ is zero, it follows from equations (\ref{2.13}) through (\ref{2.15}) that $W=0$, i.e. ($M,g$) is locally conformally flat. This completes the proof. 

\section{Yamabe Soliton With Scalar Curvature Invariant Under The Associated Vector Field}
In this section, we consider the Yamabe soliton satisfying (\ref{1.2}) and the condition $\pounds_V R = 0$ on $M$. This assumption is motivated by the fact that, if $V$ is Killing then we know that $\pounds_V R = 0$, however the converse need not be true, in view of the integrability condition (\ref{3.1}) mentioned below. Another motivation arises from the fact that, on a compact Riemannian manifold, any conformal vector field $V$ satisfies (Bourguignon and Ezin \cite{bourguignon1987scalar}) the conservation identity: $\int_M (\pounds_V R) dv_g=0$ which is satisfied by our assumption $\pounds_V R=0$. These facts naturally motivate the study of complete non-compact Riemannian manifolds endowed with a Yamabe soliton whose vector field $V$ leaves the scalar curvature $R$ invariant, i.e. satisfies $\pounds_V R = 0$.
As $V$ is conformal, it satisfies the integrability condition \cite{yano1970integral}:
\begin{equation*}
    \pounds_V R = -2R\sigma - 2(n-1)\Delta \sigma,
\end{equation*}
where $\sigma$ is the conformal scale function and $\Delta \equiv div \nabla$. As the conformal scale function for a Yamabe soliton is $\sigma = R-\rho$, the above equation assumes the form
\begin{equation}\label{3.1}
    \pounds_V R = -2R(R-\rho) - 2(n-1)\Delta R.
\end{equation}
For a Yamabe soliton with scalar curvature invariant under $V$, we state the following structure equations as lemma.
\begin{lem}
    Let $(M,g,V)$ be a Yamabe soliton whose scalar curvature $R$ is invariant under $V$. Then the following structure equations hold:\\
    $(i) \Delta R = -\frac{R(R-\rho)}{n-1}.\\
    (ii) \frac{1}{2}\Delta(R-\rho)^2 = |\nabla R|^{2} - \frac{R(R-\rho)^2}{n-1}.\\
    (iii) \frac{1}{2}\Delta R^2 = |\nabla R|^{2} - \frac{R^2(R-\rho)}{n-1}.$
\end{lem}
\textbf{Proof.} Part (i) is an immediate consequence of our hypothesis $\pounds_V R = 0$ and equation (\ref{3.1}). To prove part (ii), we compute $\Delta (R-\rho)^{2}$, to get
\begin{equation*}
    \frac{1}{2}\Delta (R-\rho)^{2} = |\nabla R|^{2} + (R - \rho)\Delta R.
\end{equation*}
Now, using our hypothesis and equation (\ref{3.1}) in the last equation, we at once get equation (ii). Finally, to prove part (iii), we find $\Delta R^{2}$, to get
\begin{equation*}
    \frac{1}{2}\Delta R^{2} = |\nabla R|^{2} + R\Delta R.
\end{equation*}
Once again, using our hypothesis and equation (\ref{3.1}) in the foregoing equation, we get (iii). This completes the proof.\\

\noindent
Next, we recall the following result of Catino, Mantegazza and Mazzieri \cite{catino2012global} ``Let ($M^n,g$) be a complete non-compact gradient Yamabe soliton with non-negative Ricci tensor and non-constant potential function $f$. If the Ricci tensor is positive definite at some point, then ($M^n,g$) is rotationally symmetric and globally equivalent to $\mathbb{R}^n$, in particular, it is locally conformally flat.'' In the case of non-positive Ricci curvature, Ma and Miquel \cite{ma2012remarks} established that a complete Yamabe soliton necessarily has constant scalar curvature provided a finite weighted Dirichlet integral condition is satisfied. Cunha \cite{cunha2022remarks} studied complete gradient Yamabe solitons with non-positive Ricci curvature along the gradient of the potential function and derived several characterization results. Building upon these developments, we investigate complete non-compact Yamabe solitons with negative Ricci tensor, as well as solitons whose scalar curvature is bounded above by the soliton constant. In this context, we obtain the following rigidity results.

\noindent
\begin{thm}
    Let $(M,g,V)$ be a complete simply connected non-compact Yamabe soliton whose scalar curvature is invariant under $V$. Further, suppose that the Ricci and scalar curvatures satisfy the conditions: 
    \begin{equation}\label{3.2}
         -(n-1)\frac{k^2}{1+r^2}g \leq Ric \leq 0, \hspace{2pt} k \in \mathbb{R}
     \end{equation}
    \begin{equation}\label{3.3}
        \int_{M \smallsetminus B(q,r)} d(x, q)^{-2} (R-\rho)^{2} < \infty, 
    \end{equation}
    where $B(q,r)$ is a ball with radius $r>0$ and center at $q$ and $d(x,q)$ is the distance from some fixed point $q \in M$, then either (i) $M$ is isometric to the Euclidean space $\mathbb{E}^{n}$ or (ii) $V$ is Killing.
\end{thm}
\textbf{Proof.} Since the scalar curvature is invariant under $V$, we have the following structure equation from Lemma 3.1 (ii):
\begin{equation}\label{3.4}
    \frac{1}{2}\Delta(R-\rho)^2 = |\nabla R|^{2} - \frac{R(R-\rho)^2}{n-1}.
\end{equation}
Following the idea of Cunha, Lemos and Roing \cite{cunha2023ricci} (see also Cunha and Silva Junior \cite{Cunha}), we consider the cut-off function $\xi_{r} \in {C_{0}}^{\infty}(B(q,2r))$ for $r>0$, such that\\
\begin{equation*}
\begin{cases}
    0\leq \xi_{r} \leq 1 & \text{in} \thinspace B(q, 2r)\\
    \xi_{r} = 1 & \text{in} \thinspace  B(q,r)\\
    |\nabla \xi_{r}|^{2} \leq \frac{K}{r^2} & \text{in} \thinspace B(q, 2r)\\
    \Delta \xi_{r} \leq \frac{K}{r^2} & \text{in} \thinspace B(q,2r),
\end{cases}
\end{equation*}
where $K>0$ is a constant. The existence of such a cut-off function under the assumption of (\ref{3.2}), has been outlined in Corollary 2.3 of Bianchi and Setti \cite{bianchi2018laplacian}. Now, fixing the cut-off function as defined above and integrating (\ref{3.4}), we obtain
 \begin{equation*}
     \int_M |\nabla R|^{2} \xi_{r} - \frac{1}{n-1}\int_M R(R-\rho)^{2}\xi_{r} = \frac{1}{2} \int_M \Delta (R-\rho)^{2} \xi_{r}.
\end{equation*}
Now, integrating by parts, we find that
\begin{eqnarray*}
    \frac{1}{2} \int_{B(q,2r)} \Delta (R-\rho)^{2} \xi_{r} &=& 
     \frac{1}{2} \int_{B(q,2r)} (\Delta \xi_{r})(R-\rho)^{2} \nonumber\\ &\leq&  \frac{1}{2} \int_{B(q,2r) \smallsetminus B(q,r)} \frac{K}{r^2}(R-\rho)^{2} \to 0
\end{eqnarray*}
as $r \to \infty$. This is feasible since the last integral is well-defined by our assumption (\ref{3.3}). Thus,
\begin{equation*}
    \int_M |\nabla R|^{2} - \frac{R(R-\rho)^{2}}{n-1} = 0.
\end{equation*}
Since $Ric \leq 0$, we have $R\leq0$, thus it follows that
\[
\nabla R=0,\qquad R(R-\rho)^2=0.
\]
Therefore, \(R\) is constant and either
\[
R=0\qquad\text{or}\qquad R=\rho.
\]
\noindent
If \(R\neq 0\), then \(R=\rho<0\). However, tracing the lower Ricci curvature bound gives
\[
-\frac{n(n-1)k^2}{1+r(x)^2}
\leq R\leq 0.
\]
Consequently, \(R(x)\to 0\) as \(r(x)\to\infty\), which contradicts the constancy of a negative \(R\). Thus,
\[
R\equiv 0.
\]
The Yamabe soliton equation (\ref{1.2}) therefore reduces to
\[
\pounds_V g=-2\rho g.
\]
\noindent
We now distinguish two cases:\\ (i) If \(\rho=0\), then \(V\) is Killing.\\
 (ii) If \(\rho\neq 0\), then \(V\) is a proper homothetic vector field. By the theorem of Yano and Nagano \cite{yano1959einstein} ``If a simply connected complete Riemannian manifold of class $C^{\infty}$ admits a one parameter group of non-isometric homothetic transformations, then it is a Euclidean space" we conclude that $M$ is isometric to $\mathbb{E}^{n}$. This completes the proof.

\begin{thm}
    Let $(M,g,V)$ be a complete simply connected non-compact Yamabe soliton whose scalar curvature is invariant under $V$. Further, suppose that $R\leq \rho$, and Ricci and scalar curvatures satisfy the conditions:
    \begin{equation}\label{3.5}
        Ric \geq -(n-1)\frac{k^2}{1+r^2}g, \hspace{2pt} k \in \mathbb{R}
     \end{equation}
    \begin{equation}\label{3.6}
        \int_{M \smallsetminus B(q,r)} d(x, q)^{-2}R^{2} < \infty. 
    \end{equation}
Then either (i) $M$ is isometric to the Euclidean space $\mathbb{E}^{n}$ or (ii) $R\equiv \rho$ and $V$ is Killing.
\end{thm}
\textbf{Proof.} Since the scalar curvature is invariant under $V$, we have the following structure equation from Lemma 3.1 (iii):
\begin{equation}\label{3.7}
    \frac{1}{2}\Delta R^2 = |\nabla R|^{2} - \frac{R^2(R-\rho)}{n-1}.
\end{equation}
Following a similar strategy as used in the proof of the previous theorem by fixing the same cut-off function that exists under the given hypothesis (\ref{3.5}) (see, Bianchi and Setti \cite{bianchi2018laplacian}), we integrate equation (\ref{3.7}), to obtain
 \begin{equation*}
     \int_M |\nabla R|^{2} \xi_{r} - \frac{1}{n-1}\int_M R^2(R-\rho)\xi_{r} = \frac{1}{2} \int_M (\Delta R^{2}) \xi_{r}.
\end{equation*}
Now, integrating by parts, we find that
\begin{eqnarray*}
    \frac{1}{2} \int_{B(q,2r)} (\Delta R^{2}) \xi_{r} &=& 
     \frac{1}{2} \int_{B(q,2r)} (\Delta \xi_{r})R^{2} \nonumber\\ &\leq&  \frac{1}{2} \int_{B(q,2r) \smallsetminus B(q,r)} \frac{K}{r^2}R^{2} \to 0
\end{eqnarray*}
as $r \to \infty$. This is feasible since the last integral is well-defined by our assumption (\ref{3.6}). Thus,
\begin{equation*}
    \int_M |\nabla R|^{2} - \frac{R^2(R-\rho)}{n-1} = 0.
\end{equation*}
Since $R\leq\rho $ by hypothesis, 
\[
\nabla R=0,\qquad R^2(R-\rho)=0.
\]
Consequently, $R$ is constant and either $R=0$ or $R=\rho \ne 0$.
\noindent
If \(R=0\), then we distinguish two cases:\\ (i) If \(\rho=0\), then \(R=\rho=0\), and hence \(V\) is Killing.\\
   (ii)  If \(\rho\neq 0\), then \(V\) is a proper homothetic vector field. Once again, by the theorem of Yano and Nagano, \(M\) is isometric to the Euclidean space \(\mathbb{E}^n\).\\ On the other hand, if $R=\rho \ne 0$, then the Yamabe soliton equation (\ref{1.2})
implies that \(V\) is Killing. This completes the proof.\\

\noindent
Now, let us recall the following results due to Yau \cite{yau1976some} and Schoen-Yau \cite{schoen1994lectures}.

\begin{lem} [Yau]Let $u$ be a non-negative smooth subharmonic function on a complete Riemannian manifold $M$. If $u \in L^{p} (M)$ for $p > 1$, then $u$ is a constant.
\end{lem}

\begin{lem}[Schoen-Yau] If $f$ is a non-negative subharmonic function in $B(q,2r)$ contained in $M$, then the following inequality holds:
\begin{equation*}
    \int_{B(q,r)} |\nabla f|^{2} \leq \frac{K}{r^2} \int_{B(q,2r)} f^{2},
\end{equation*}
where $B(q,r)$ is a ball with radius $r>0$ and center at $q$ and $K>0$ is a real constant.
\end{lem}

\noindent
Here, we use the notation $L^{p} (M) = \{u: M \to \mathbb{R}; \int_M |u|^{p} < +\infty\}$ for each $p \geq 1$.\\

\noindent
A function $f$ is subharmonic if $\Delta f \geq 0$. Further, a Riemannian manifold $(M, g)$ is said to be parabolic if the unique subharmonic functions on $M$ which are bounded from above are constant functions, i.e., if $u \in C^{\infty}(M)$ with $\Delta u \geq 0$ and $sup_M u < +\infty$, then $u$ is a constant.\\

\noindent
\noindent
We also recall the following maximum principle at infinity (Al\'{i}as et al. \cite{alias2019maximum}).

\begin{lem} [Al\'{i}as-Caminha-Nascimento] Let $(M,g)$ be a complete, non-compact Riemannian manifold and $X$ be an arbitrary smooth vector field on $M$. Assume that there exists a non-negative, non-identically vanishing function $u \in C^{\infty} (M)$ which converges to zero at infinity and $g(\nabla u, X) \geq 0$. If $div X \geq 0$ on $M$, then $g(\nabla u, X) \equiv 0$ on $M$. 
\end{lem}

\noindent
A continuous function $u \in C^{0} (M)$ is said to converge to zero at infinity if it satisfies the condition
\begin{equation*}
    \lim_{d(x, x_0) \to \infty} u(x) = 0,
\end{equation*}
where $d(., x_0):M \to [0, \infty)$ denotes the Riemannian distance of a complete, non-compact Riemannian manifold $M$ measured from a fixed point $x_0 \in M$.\\

\noindent
For a complete gradient Yamabe soliton given by (\ref{1.3}), we recall the following result of Shaikh, Cunha and Mandal \cite{shaikh}.
\begin{thm}[Shaikh-Cunha-Mandal]
Let $(M,g,f,\lambda)$ be an oriented, connected Riemannian manifold satisfying (\ref{1.3}), with potential function $f \ge K > 0$ for some real constant $K$, and assume that the scalar curvature satisfies $R \le \rho$. 
If any one of the following conditions holds:\\
    (i) $M$ is parabolic,\\
    (ii) $|\nabla f| \in L^{1}(M)$,\\
    (iii) $\dfrac{1}{f} \in L^{p}(M)$ for some $p>1$,\\
    (iv) $M$ has linear volume growth,\\
then $M$ has constant scalar curvature.
\end{thm}
\noindent
Motivated by this result, we derive the following characterization result for a complete simply connected non-compact Yamabe soliton under assumptions on the scalar curvature, parabolicity and linear volume growth.
\begin{thm}
    Let $(M,g,V)$ be a complete simply connected non-compact Yamabe soliton whose scalar curvature is invariant under $V$, and $R \in [0, \rho]$. Then either $M$ is isometric to the Euclidean space $\mathbb{E}^{n}$ or the scalar curvature is constant and $V$ is Killing, if any one of the following conditions hold:\\
    (i) $M$ is parabolic,\\
    (ii) $R \in L^{p}(M)$ for $p>1$,\\
    (iii) $M$ has linear volume growth,\\
    (iv) $R$ converges to zero at infinity.
\end{thm}
\textbf{Proof.} As $\pounds_V R = 0$ by hypothesis, equation (i) of Lemma 3.1 holds, i.e.,
\begin{equation}\label{3.8}
    \Delta R = -\frac{R(R-\rho)}{n-1}.
\end{equation}
Also, as $0\leq R\leq \rho$, from the preceding equation, we infer that $R$ is a subharmonic function. To prove part (i), since $R$ is bounded above and $M$ is parabolic, $R$ is a constant. Since $R$ is constant, equation (\ref{3.8}) yields
\begin{equation*}
R(R-\rho)=0.
\end{equation*}
Consequently, either $R=0$ or $R=\rho$. We now distinguish the following cases. If \(R=0\) and \(\rho=0\), then \(R=\rho\), and hence the soliton vector field \(V\) is Killing. If \(R=0\) and \(\rho\neq 0\), then \(V\) is a proper homothetic vector field. Consequently, by the theorem of Yano and Nagano, \(M\) is isometric to the Euclidean space \(\mathbb{E}^n\). On the other hand, if \(R=\rho\), the soliton equation immediately implies that \(V\) is Killing.\\

\noindent
For part (ii), since $R \in L^{p}(M)$ for $p > 1$, we invoke Lemma 3.2 to infer that $R$ is a constant. At this stage, reasoning with the same arguments as in the last part of the proof of part (i), we arrive at our conclusion.\\

\noindent
In order to prove part (iii), since the manifold has linear volume growth, we have volume of $B(q,r)$, i.e., $V(B(q,r)) \leq C r$, for some real constant $C > 0$. Therefore, using our hypothesis, applying Lemma 3.3 and noting equation (\ref{3.8}), for the smooth function $R$, we achieve
 \begin{eqnarray*}
     \int_{B(q,r)} |\nabla R|^{2} &\leq& \frac{K}{r^2} \int_{B(q,2r)} R^{2} \nonumber\\ &\leq& \frac{K\rho^2}{r^2}V(B(q,2r)) \nonumber\\ &\leq& \frac{K\rho^2}{r^2}C r \nonumber\\ &=& \frac{2K\rho^2 C}{r} \to 0
 \end{eqnarray*}
 as $r \to \infty$. Therefore,
 \begin{equation*}
   \lim_{r\to \infty} \int_{B(q,r)}|\nabla R|^{2} =   \int_M |\nabla R|^{2} = 0.
 \end{equation*}
This implies that $R$ is constant. Now, reasoning with the same arguments as in the last part of the proof of part (i), our conclusion follows.\\

\noindent
We prove part (iv) by contradiction. Suppose $R$ is non-constant on $M$. We consider the function $u = R$. By hypothesis $R$ is non-negative and converges to zero at infinity. Let us consider the smooth vector field $X = \nabla R$ on $M$. For this vector field, we have
\begin{equation*}
    g(\nabla u, X) = |\nabla R|^{2} \geq 0.
\end{equation*}
Also, $div X = div (\nabla R) = \Delta R = -\frac{R(R-\rho)}{n-1}$ by (\ref{3.8}). That is, $div X \geq 0$ on $M$. Hence, by Lemma 3.4, $R$ is constant on $M$, thus arriving at a contradiction. Therefore, $R$ is constant. As $R$ is constant and converges to zero at infinity, we have $R= 0$, if $\rho \ne 0$, $V$ is non-Killing homothetic, and so applying the result of Yano and Nagano \cite{yano1959einstein} shows that $M$ is isometric to $\mathbb{E}^{n}$. If $\rho =0$, then $V$ is Killing.\\

\noindent
\section{Yamabe Solitons In K\"ahler Geometry} An almost Hermitian manifold $M$ is a real $2n$-dimensional smooth manifold with a $(1,1)$ tensor field $J$ and a Riemannian metric $g$ such that  $J{^2} = -I$ and $g(JX,JY) = g(X,Y)$ for arbitrary vector fields $X$, $Y$ on $M$.
If $J$ is integrable, i.e., the Nijenhuis tensor $N$ defined by $N[X,Y] = [JX, JY] - [X,Y] - J[JX, Y] - J[X, JY]$ vanishes, then $M$ is a Hermitian manifold.
An almost Hermitian manifold is said to be an almost  K\"ahler manifold if the fundamental $2$-form $\Omega$ defined by $\Omega(X,Y)= g(X,JY)$ is closed i.e., $d\Omega = 0$ ($d$ is the exterior derivative operator). An almost  K\"ahler manifold whose underlying almost complex structure $J$ is integrable i.e., the Nijenhuis tensor of $J$ vanishes on $M$, is known as a  K\"ahler manifold. It is known that for a  K\"ahler manifold $\nabla J = 0$, where $\nabla$
is the Riemannian connection of $g$. A vector field $V$ on a  K\"ahler manifold is said to be real holomorphic (also known as analytic) if $\pounds_V J = 0$. An easy computation shows that this condition is equivalent to $J \nabla_X V=\nabla_{JX}V$ for all $X \in \mathfrak{X}(M)$. For details, we refer to Yano \cite{Yano1965}.\\

\noindent
We recall a rigidity result due to Ornea and Verbitsky \cite{ornea}, which asserts that every real holomorphic conformal vector field on a K\"ahler manifold of real dimension greater than two is necessarily homothetic. This result may be regarded as a generalization of the classical theorem of Goldberg \cite{todd_1964}, according to which every closed conformal vector field on a K\"ahler manifold is homothetic and real holomorphic. For completeness, we present an alternative proof of the result of Ornea and Verbitsky. We then establish an application of this rigidity property to Yamabe solitons. 

\begin{thm}[Ornea-Verbitsky]
    A conformal vector field $V$ which is also real holomorphic on a  K\"ahler manifold of real dimension $>2$, is necessarily homothetic.
\end{thm}

\noindent
\textbf{An Alternative Proof.} We recall the following commutation formula (Sharma and Deshmukh \cite{Sharma-Deshmukh}, Pg. 24):
\begin{equation*}
    (\pounds_V\nabla_X T - \nabla_X \pounds_V T - \nabla_{[V,X]}T)Y = (\pounds_V \nabla)(X,TY) - T((\pounds_V \nabla)(X,Y))
\end{equation*}
for a tensor field $T$ of type $(1,1)$, substitute $J$ for $T$, and eventually use the  K\"ahlerian property: $\nabla J =0$, alongwith our hypothesis $\pounds_V J = 0$, in order to get
\begin{equation}\label{4.1}
    (\pounds_V \nabla)(X,JY) - J((\pounds_V \nabla)(X,Y)) = 0.
\end{equation}
Using the following integrability condition (Yano \cite{yano1970integral}) for a conformal vector field $V$ defined by $\pounds_V g=2\sigma g$:
\begin{equation*}
    (\pounds_V \nabla)(X,Y) = (X \sigma)Y + (Y \sigma)X - g(X,Y)\nabla \sigma
\end{equation*}
in (\ref{4.1}) and taking inner product with an arbitrary vector field $Z$ provides
\begin{equation*}
     g(J\nabla \sigma, Y)g(X,Z) - g(JX,Y)g(\nabla \sigma, Z) + g(\nabla \sigma, Y)g(JX, Z) - g(X,Y)g(J\nabla \sigma, Z) = 0.
\end{equation*}
Contracting the foregoing equation with respect to $X$ and $Z$ and using the skew-symmetric property: $g(JX,Y) = - g(X, JY)$, gives $(2n - 2)g(JY, \nabla \sigma) = 0$. As $Y$ is arbitrary, $J$ is anti self-adjoint and $2n > 2$, we get $J \nabla \sigma = 0$. Since $J$ is non-degenerate, $\nabla \sigma =0$, hence $V$ is homothetic. This completes the proof.\\

\noindent
We apply Theorem 4.1 to the case of a Yamabe soliton $(M,g,V)$ for which $V$ is conformal with the conformal scale function $\sigma = R - \rho$, and obtain
\begin{cor}
If a  simply connected, complete K\"ahler manifold ($M,g,J$) of real dimension $2n > 2$ is such that it is a Yamabe soliton with its associated vector field $V$ as a non-Killing real holomorphic vector field, then ($M,g,J$) is isometric to  the complex Euclidean space $\mathbb{C}^n$.
\end{cor}

\noindent
\textbf{Proof.} Under the given hypothesis, invoking Theorem 4.1, $R$ is a constant. Now, appealing to equation (\ref{3.1}) at once gives $R(R-\rho) = 0$. That is, either (i) $R=0$ or (ii) $R=\rho \ne 0$ and $V$ is Killing. The case (ii) is ruled out by our hypothesis. In case (i), $\rho \ne 0$ otherwise $V$ would become Killing contradicting our hypothesis, so $V$ is non-Killing homothetic. Applying the aforementioned result of Yano and Nagano \cite{yano1959einstein} we conclude that ($M,g,J$) is isometric to the Euclidean space $\mathbb{E}^{2n}$ and hence to the complex Euclidean space $\mathbb{C}^n$, completing the proof.

\section{Acknowledgements} R. Poddar was supported by the Anusandhan National Research Foundation (ANRF), Government of India, in the form of a National PostDoctoral Fellowship (N-PDF), Grant No.: PDF/2025/002320.

\section{Statements and Declarations}

\textbf{Competing Interests}: The authors have no relevant financial or non-financial interests to disclose.\\

\noindent 
\textbf{Data Availability}: Data sharing is not applicable to this article as no datasets were generated or analysed during the current study.\\

\noindent
\textbf{Non-Usage Of Artificial Intelligence}: No Artificial Intelligence has been used in the
preparation of this article.


\begin{thebibliography}{100}

\bibitem{alias2019maximum}Al\'{i}as, L., Caminha, A. and Nascimento, F.: A maximum principle at infinity with applications to geometric vector fields. {\em J. Math. Anal. Appl.} \textbf{474}, 242-247 (2019)


\bibitem{bianchi2018laplacian}Bianchi, D. and Setti, A.: Laplacian cut-offs, porous and fast diffusion on manifolds and other applications. {\em Calc. Var. Partial Differ. Equ.} \textbf{57}, 4 (2018)


\bibitem{bourguignon1987scalar}Bourguignon, J. and Ezin, J.: Scalar curvature functions in a conformal class of metrics and conformal transformations. {\em Trans. Amer. Math. Soc.} \textbf{301}, 723-736 (1987)


\bibitem{brendle2007convergence}Brendle, S.: Convergence of the Yamabe flow in dimension 6 and higher. {\em Inventiones Math.} \textbf{170}, 541-576 (2007)

\bibitem{burchard2008explicit}Burchard, A., McCann, R.J. and Smith, A.:  Explicit Yamabe flow of an asymmetric cigar. {\em Methods Appl. Anal.} \textbf{15}, 065-080 (2008)

\bibitem{Cao-Sun-Zhang2011}Cao, H.-D., Sun, X. and Zhang, Y.: On the structure of gradient Yamabe solitons, {\em Math. Res. Lett.} \textbf {19} (2011), arXiv: 1108.6316v2 [math.DG] 22 Sept 2011.

\bibitem{catino2012global}Catino, G., Mantegazza, C. and Mazzieri, L.: On the global structure of conformal gradient solitons with nonnegative Ricci tensor. {\em Commun. Contemp. Math.} \textbf{14}, 1250045 (2012)

\bibitem{di2008yamabe} Cerbo, L.F.D. and Disconzi, M.M.: Yamabe solitons, determinant of the Laplacian and the uniformization theorem for Riemann surfaces. {\em Lett. Math. Phys.} \textbf{83}, 13-18 (2008)

\bibitem{C-D}Chen, B.Y. and Deshmukh, S.:  A note on Yamabe solitons. {\em Balkan J. Geom. Applns}. \textbf{23}, 37-43 (2018) 

\bibitem{chow1992yamabe}Chow, B.: The Yamabe flow on locally conformally flat manifolds with positive Ricci curvature. {\em Commun. Pure Appl. Math.} \textbf{45}, 1003-1014 (1992)

\bibitem{lu2006hamilton}Chow, B., Lu, P. and Ni, L.: Hamilton’s Ricci Flow Graduate Studies in Mathematics, 77, Amer. Math. Soc., Providence, RI. (2006)

\bibitem{cunha2023ricci}Cunha, A. W., Lemos, R. and Roing, F.: On Ricci-Bourguignon solitons: Triviality, uniqueness and scalar curvature estimates. {\em J.  Math. Anal. Appl.} \textbf{526}, 127333 (2023)

\bibitem{Cunha}Cunha, A.W., Silva Junior, A.N.: On non-compact Cotton solitons. {\em Lett. Math. Phys.} \textbf{112}, 87 (2022)

\bibitem{cunha2022remarks}Cunha, A.W.: Remarks on scalar curvature of gradient Yamabe solitons with non-positive Ricci curvature. {\em Diff. Geom. Appln.} \textbf{80} pp. 101843 (2022)

\bibitem{daskalopoulos2013classification}Daskalopoulos, P. and Sesum, N.: The classification of locally conformally flat Yamabe solitons. {\em Adv. Math.} \textbf{240}, 346-369 (2013)

\bibitem{deshmukh2018note}Deshmukh, S. and Chen, B.: A note on Yamabe solitons. {\em Balkan J. Geom. Applns.} \textbf{23}, 37-43 (2018)

\bibitem{Derdzinski}Derdzinski, A.: Self-dual Kaehler manifolds and Einstein manifolds of dimension four. {\em Compositio Math.} \textbf{49}, 405-433 (1983)

\bibitem{EIMM}Eardley, D.M., Isenberg, J., Marsden, J. and Moncrief, V.: Homothetic and conformal symmetries of solutions to Einstein's equations, {\em Commun. Math. Phys}. {\bf 106}, 137-158 (1986)

\bibitem{fujii2021classification}Fujii, S. and Maeta, S.: Classification of generalized Yamabe solitons in Euclidean spaces. {\em Internat. J. Math.} \textbf{32}, 2150022 (2021)

\bibitem{Gebarowski1994}Gebarowski, A.: Doubly warped products with harmonic Weyl conformal curvature tensor, {\em Colloq. Math.} {\bf 67}, 73-89 (1994)

\bibitem{todd_1964} Goldberg, S.I.: Curvature and Homology, {\em Academic Press}, N.Y. 1964.

\bibitem{hamilton1988ricci}Hamilton, R.: The Ricci flow on surfaces, Mathematics and general relativity. {\em Contemp. Math}. \textbf{71}, 237-261 (1988)

\bibitem{hsu2012note}Hsu, S.Y.:  A note on compact gradient Yamabe solitons. {\em J. Math. Anal. Appl}. \textbf{388}, 725-726 (2012)


\bibitem{Munteanu-Sesum}Munteanu, O. and Sesum, N.: On gradient Ricci solitons, {\em J. Geom. Anal}. {\bf 23}, 539-561 (2013)

\bibitem{ma2012remarks}Ma, L. and Miquel, V.: Remarks on scalar curvature of Yamabe solitons. {\em Ann. Glob. Anal. Geom}. \textbf{42}, 195-205 (2012)

\bibitem{ma}Ma, L. and Cheng, L.: Properties of complete non-compact Yamabe solitons. {\em Ann. Glob. Anal. Geom}. \textbf{40}, 379-387 (2011)

\bibitem{maeta}Maeta, S.: Structure of generalized yamabe solitons and its applications. {\em Proc. Edin. Math. Soc}. \textbf{67}, 336-348 (2024)

\bibitem{O'Neill}O'Neill, B.: Semi-Riemanniann Geometry with applications to Relativity. {\em Academic Press}, N.Y., (1983)

\bibitem{ornea}Ornea, L. and Verbitsky, M.: Locally conformally Kähler manifolds admitting a holomorphic conformal flow. {\em Math. Z}. \textbf{273}, 605-611 (2013)

\bibitem{poddar2024remarks}Poddar, R., Sharma, R. and Balasubramanian, S.: Remarks on real and complex Yamabe solitons. {\em J. Geom}. \textbf{115}, 23 (2024)

\bibitem{schoen1994lectures}Schoen, R. and Yau, S.-T.: Lectures on differential geometry. {\em International Press Cambridge}, MA (1994)


\bibitem{shaikh}Shaikh, A., Cunha, A.W. and Mandal, P.: Some characterizations of gradient Yamabe solitons. {\em J. Geom. Phys}. \textbf{167} pp. 104293 (2021)

\bibitem{Sharma-Deshmukh}Sharma, R. and Deshmukh, S.: Conformal vector fields, Ricci solitons and related topics. {\em Springer Nature}, Singapore (2024) 

\bibitem{Yano1965}Yano, K.: Differential geometry on complex and almost complex spaces. {\em Pergamon Press}, N.Y. (1965)

\bibitem{yano1970integral}Yano, K.: Integral formulas in Riemannian geometry. {\em Marcel Dekker}, N.Y. (1970)

\bibitem{yano1959einstein}Yano, K. and Nagano, T.: Einstein spaces admitting a one-parameter group of conformal transformations. {\em Ann. Math}. \textbf{69}, 451-461 (1959)

\bibitem{yau1976some}Yau, S.-T.: Some function-theoretic properties of complete Riemannian manifold and their applications to geometry. {\em Indiana Univ. Math. J}. \textbf{25}, 659-670 (1976)

\end{thebibliography}
\end{document}